\documentclass[11pt,a4paper]{article}
\usepackage[T1]{fontenc}
\usepackage{iftex}
\ifPDFTeX\usepackage[utf8]{inputenc}\fi
\usepackage{lmodern}
\usepackage[margin=18mm]{geometry}
\usepackage{amsmath,amssymb,amsthm,mathtools,booktabs,array,needspace}
\usepackage{microtype}
\usepackage[colorlinks=true,linkcolor=blue,citecolor=blue,urlcolor=blue]{hyperref}
\hypersetup{pdftitle={Strong Edge-Colouring of Graphs with Forbidden Induced Stars},pdfauthor={Xiaolei Lu and Yong-De Feng}}
\newtheorem{theorem}{Theorem}[section]
\newtheorem{lemma}[theorem]{Lemma}
\newtheorem{proposition}[theorem]{Proposition}
\newtheorem{corollary}[theorem]{Corollary}
\theoremstyle{remark}

\newcommand{\chis}{\chi'_s}
\newcommand{\cgraph}{\mathcal C}

\numberwithin{equation}{section}
\title{Strong Edge-Colouring of Graphs with Forbidden Induced Stars}
\author{Xiaolei Lu\qquad Yong-De Feng\thanks{Corresponding author. Email: \href{mailto:ydfengxj@163.com}{ydfengxj@163.com}.}\\[3pt]
\small College of Mathematics and Systems Science, Xinjiang University,\\
\small Urumqi, Xinjiang 830017, China}
\date{}
\begin{document}
\maketitle
\begin{abstract}
We distinguish two mechanisms for strong edge-colouring in graphs with forbidden induced stars. For an edge-covering family of cliques with bounded vertex membership and pairwise intersections of size $o(\Delta)$, we prove that both strong chromatic indices are asymptotic to the maximum number of edges incident with a covering clique. This yields the sharp worst-case coefficient $1/2$, extends the line-graph case to intersection graphs of bounded-rank linear hypergraphs, and applies to arbitrary induced conflict subgraphs with sufficiently large load. Without this representation, we prove asymptotically sharp degeneracy coefficients $25/18$ and $49/32$ for squared line graphs of $K_{1,4}$-free and $K_{1,5}$-free graphs. A common core budget and a variance estimate extend the method to larger forbidden stars. The extremal degeneracy constructions satisfy the load theorem, making the separation between degeneracy and colouring explicit. We also give an all-degree Erd\H{o}s--Ne\v{s}et\v{r}il bound for claw-free graphs and exact-colouring consequences for cobipartite and chordal graphs.
\end{abstract}

\section{Introduction}
All graphs are finite and simple. A strong edge-colouring partitions the edges of a graph $G$ into induced matchings. Write $\chis(G)$ for its minimum number of colours and $\chi'_{s,\ell}(G)$ for its list analogue. The \emph{conflict graph} $X=\cgraph(G)=L(G)^2$ has vertex set $E(G)$; two distinct edges are adjacent in $X$ if they share an endpoint or have adjacent endpoints. Thus
\begin{equation}\label{eq:conflict}
 \chis(G)=\chi(\cgraph(G)),\qquad \chi'_{s,\ell}(G)=\chi_\ell(\cgraph(G)).
\end{equation}
Both indices are zero when $G$ is edgeless. We write $\Delta=\Delta(G)$, use $N_G(v)$ and $N_G[v]$ for open and closed neighbourhoods, and write $e_G(U)$ for the number of edges induced by $U$. The degeneracy of a graph is the maximum minimum degree of its nonempty induced subgraphs; degeneracy at most $d$ implies list chromatic number at most $d+1$.

For general graphs, Molloy and Reed~\cite{MR1997} first obtained a coefficient strictly below two. Subsequent asymptotic bounds include $1.93$~\cite{BJ2018}, $1.835$~\cite{BPP2022} and $1.772$~\cite{HJK2022}; the recent preprint~\cite{DHKV2026} reports $1.73$ using local flag algebras. These ordinary-colouring bounds provide context, whereas our sharpness statements concern degeneracy and our structural load theorem also applies to lists.

A graph is $K_{1,N}$-free if it has no induced star on $N$ leaves. The case $N=3$ is the class of claw-free graphs, which contains every line graph. D\k{e}bski, Junosza-Szaniawski and \'Sleszy\'nska-Nowak~\cite{DJS2020} proved the star-specific bound $(2-1/(N-2))\Delta^2$ for $N\ge4$. Our core bounds strengthen these star-specific coefficients and apply to lists. All asymptotic statements below are uniform in the order of $G$, with the forbidden-star order fixed.

\begin{theorem}\label{thm:staroverview}
For $N\in\{4,5\}$, every $K_{1,N}$-free graph satisfies
\[
 \chi'_{s,\ell}(G)\le(C_N+o(1))\Delta^2,
 \qquad C_4=25/18,\quad C_5=49/32.
\]
Both coefficients are asymptotically sharp for the degeneracy of $L(G)^2$.
\end{theorem}
For every fixed $N\ge6$, the same core method gives the coefficients in Theorem~\ref{thm:general}. Sharpness above refers to degeneracy: the sequences $G_{3,h}$ and $G_{4,h}$ constructed below have ordinary and list strong chromatic coefficients $5/18$ and $7/32$, respectively (Proposition~\ref{prop:incidencecolour}).

The sharp degeneracy coefficients cannot be lowered by improving reverse greedy colouring alone. Our complementary result identifies a setting in which colour reuse is asymptotically optimal. If $\mathcal Q$ covers $E(G)$ by cliques, each vertex belongs to at most a fixed number $b$ of them, and distinct cliques intersect in $o(\Delta)$ vertices, then Theorem~\ref{thm:load} gives
\[
 \chi'_{s,\ell}(G)=(1+o(1))\max_{Q\in\mathcal Q}
 \left(\sum_{v\in Q}d_G(v)-\binom{|Q|}{2}\right)
 \le(1/2+o(1))\Delta^2.
\]
Such graphs are $K_{1,b+1}$-free: independent neighbours of a vertex must use distinct covering cliques through it. This is an additional structural hypothesis, not a bound for every graph with that forbidden star. The proof extends the wedge representation to a clique-incidence hypergraph and applies Kahn's theorem~\cite{Kahn1996}. The contribution here is the overlap-to-codegree estimate and load formula, rather than a new hypergraph colouring theorem or a new clique-cover representation.

For claw-free graphs we obtain a finite-degree result. The Erd\H{o}s--Ne\v{s}et\v{r}il conjecture, discussed in~\cite{FSGT1990}, asserts
\begin{equation}\label{eq:EN}
 \chis(G)\le M_\Delta,\qquad
 M_D=\begin{cases}5D^2/4,&D\text{ even},\\(5D^2-2D+1)/4,&D\text{ odd}.
 \end{cases}
\end{equation}
\begin{theorem}\label{thm:overview}
Every claw-free graph $G$ of maximum degree $\Delta$ satisfies
\begin{equation}\label{eq:mainoverview}
 \chis(G)\le M_\Delta.
\end{equation}
If $\Delta\ge1$, it also satisfies
\begin{equation}\label{eq:coarseoverview}
 \chis(G)\le\left\lfloor\frac65\Delta^2+\frac14\right\rfloor.
\end{equation}
\end{theorem}

The published bound
\begin{equation}\label{eq:published}
 \chis(G)\le\tfrac98\Delta^2+\Delta\qquad(G\text{ claw-free})
\end{equation}
from~\cite{DJS2020} already implies~\eqref{eq:EN} for $\Delta\ge12$. Our contribution here is an all-degree proof with the odd-degree correction, rather than an improved asymptotic coefficient. The strong-clique bound $\omega(\cgraph(G))\le\Delta^2+\Delta/2$ of~\cite{DS2021} is a distinct result. For subcubic claw-free graphs, Lin and Lin~\cite{LL2023} proved the stronger bound seven in the absence of a triangular-prism component; the prism needs nine colours. Our degree-three argument serves only to keep the all-degree proof self-contained.

Section~\ref{sec:line} proves the load theorem, its line-graph specialization and the necessity of controlling clique overlap. Section~\ref{sec:claw} develops the conflict-core budget, proves the forbidden-star bounds and compares degeneracy with colouring. Section~\ref{sec:perfect} records exact-colouring consequences.
\section{Clique covers and asymptotically exact colour reuse}\label{sec:line}
Let $\mathcal Q$ be a family of distinct cliques of size at least two covering every edge of $G$. Suppose every vertex belongs to at most $b$ members, where $b$ is fixed. Put
\[
 \lambda=\max\bigl(\{1\}\cup\{|Q\cap R|:Q,R\in\mathcal Q,\ Q\ne R\}\bigr).
\]
For $\varnothing\ne S\subseteq E(G)$ define its \emph{clique load}
\[
 W_S=\max_{Q\in\mathcal Q}|\{e\in S:e\cap Q\ne\varnothing\}|,
 \qquad W=W_{E(G)}.
\]
This is the Krausz $(b,\lambda)$-cover framework studied in~\cite{GMS2013}; its correspondence with bounded-rank hypergraph intersection graphs is classical. Our additional conclusion concerns strong colouring. All conflicts are measured in $G$, including witnesses outside $S$.

\needspace{12\baselineskip}
\begin{theorem}[Clique-load formula]\label{thm:load}
For each fixed $b$, uniformly over the covers above, if $W_S\to\infty$ and $\lambda(\Delta+1)=o(W_S)$, then
\begin{equation}\label{eq:loadcore}
 W_S\le\omega(\cgraph(G)[S])\le\chi(\cgraph(G)[S])
 \le\chi_\ell(\cgraph(G)[S])=(1+o(1))W_S.
\end{equation}
In particular, if $\Delta\to\infty$ and $\lambda=o(\Delta)$, then
\begin{equation}\label{eq:loadglobal}
 \chis(G)\sim\chi'_{s,\ell}(G)\sim W,
 \qquad W=\max_{Q\in\mathcal Q}
 \left(\sum_{v\in Q}d_G(v)-\binom{|Q|}{2}\right)
 \le\binom{\Delta+1}{2}.
\end{equation}
The resulting worst-case coefficient $1/2$ is sharp, even for $b=1$.
\end{theorem}
\begin{proof}
Write $P(v)=\{Q\in\mathcal Q:v\in Q\}$. For each $uv\in S$ introduce a distinct private vertex $p_{uv}$ and the hyperedge
\[
 H_{uv}=P(u)\cup P(v)\cup\{p_{uv}\}.
\]
Since $uv$ is covered, $P(u)\cap P(v)\ne\varnothing$, and the hypergraph $\mathcal H_S$ has rank at most $2b$. Private vertices distinguish repeated supports. Two hyperedges intersect precisely when their original edges share an endpoint or have endpoints in a common covering clique. The latter condition is equivalent to adjacency of those endpoints in $G$. Thus
\[
 L(\mathcal H_S)\cong\cgraph(G)[S],\qquad
 \Delta(\mathcal H_S)=W_S.
\]
For distinct covering cliques $Q,R$, a hyperedge containing both corresponds either to an edge incident with $Q\cap R$, or to an edge between $Q\setminus R$ and $R\setminus Q$. The first type contributes at most $\lambda\Delta$. For the second type, each $u\in Q\setminus R$ lies in at most $b$ covering cliques, none equal to $R$, each meeting $R$ in at most $\lambda$ vertices. It therefore has at most $b\lambda$ neighbours in $R$. Since $|Q|\le\Delta+1$, this proves
\begin{equation}\label{eq:covercodegree}
 \Delta_2(\mathcal H_S)\le (b+1)\lambda(\Delta+1).
\end{equation}
Pairs involving a private vertex have codegree at most one. The ordinary-colouring precursor is the theorem of Pippenger and Spencer~\cite{PS1989} for almost-regular uniform hypergraphs with small codegrees. Kahn's theorem~\cite{Kahn1996} states that bounded-rank hypergraphs with maximum degree $D\to\infty$ and maximum codegree $o(D)$ have list chromatic index $(1+o(1))D$. Applying it to $\mathcal H_S$ gives the upper bound in~\eqref{eq:loadcore}. Edges incident with one covering clique pairwise conflict, giving its lower bound.

For $S=E(G)$, choose a vertex of degree $\Delta$. Its neighbours are covered by at most $b$ cliques through it, so some covering clique has at least $1+\Delta/b$ vertices. Consequently $W\ge\Delta^2/(2b^2)$. The assumption $\lambda=o(\Delta)$ therefore implies the hypothesis of~\eqref{eq:loadcore}. The displayed formula for $W$ counts edges incident with a clique once. For $q=|Q|\le\Delta+1$,
\[
 \sum_{v\in Q}d_G(v)-\binom q2
 \le q\Delta-\binom q2\le\binom{\Delta+1}{2},
\]
since the difference in the last inequality is $(\Delta-q)(\Delta-q+1)/2\ge0$. Finally, $G=K_{\Delta+1}$, covered by itself, has both indices equal to $\binom{\Delta+1}{2}$.
\end{proof}

\begin{corollary}\label{cor:linearroot}
Fix $b$. If $G$ is the intersection graph of a linear hypergraph of rank at most $b$, then, as $\Delta(G)\to\infty$, both strong chromatic indices are asymptotic to the clique load in~\eqref{eq:loadglobal} and are at most $(1/2+o(1))\Delta(G)^2$.
\end{corollary}
\begin{proof}
For each root vertex take the clique of root hyperedges containing it, discarding cliques of size less than two. Each vertex of $G$ belongs to at most $b$ such cliques; linearity makes distinct covering cliques intersect in at most one vertex. Apply Theorem~\ref{thm:load}. Equivalently, the theorem applies whenever $E(G)$ has a clique partition with at most $b$ parts through each vertex. No girth condition is needed.
\end{proof}

\begin{corollary}[Wedge load for simple roots]\label{thm:wedgeload}
For a simple graph $R$ with at least one wedge, put $D=\Delta(L(R))$ and
\[
 W(R)=\max_z\left\{\binom{d_R(z)}2+
                  \sum_{w\in N_R(z)}(d_R(w)-1)\right\}.
\]
Uniformly as $D\to\infty$, both strong chromatic indices of $L(R)$ are asymptotic to $W(R)\le\binom{D+1}{2}$.
\end{corollary}
\begin{proof}
Use the covering cliques consisting of the root edges through each vertex. They have membership at most two and overlap at most one. An edge of $L(R)$ is a wedge of $R$; its endpoints meet the covering clique at $z$ precisely when the wedge contains $z$. Counting wedges centred at $z$ and at its neighbours gives $W(R)$, so Theorem~\ref{thm:load} applies.
\end{proof}
For a $d$-regular simple root, $W(R)=3d(d-1)/2$ and $D=2d-2$, giving coefficient $3/8$. More generally, the same theorem covers line graphs of loopless multigraphs whose maximum edge multiplicity is $o(D)$: their pairwise overlaps are at most that multiplicity. This extends the load mechanism beyond simple roots.

\paragraph{Why the overlap hypothesis matters.}
Replace each vertex of $C_5$ by a $t$-clique $V_i$ and join consecutive cliques completely, with indices modulo five. The five cliques $V_i\cup V_{i+1}$ give membership two and maximum overlap $t$, while $\Delta=3t-1$ and $W=4t^2-t$. All $5t^2$ edges between consecutive parts pairwise conflict. Give them distinct colours; the $\binom t2$ edges inside $V_i$ can reuse distinct colours from the $t^2$ edges between $V_{i+2}$ and $V_{i+3}$. These are the only reused pairs and they do not conflict. Hence
\[
 \chis(G)=5t^2=(5/9+o(1))\Delta^2,
 \qquad \chis(G)/W\longrightarrow5/4.
\]
Thus bounded membership alone implies neither the load formula nor the coefficient $1/2$. Conversely, for fixed $b$ and $\varepsilon>0$, Theorem~\ref{thm:load} implies that $\chi'_{s,\ell}(G)>(1/2+\varepsilon)\Delta^2$ forces overlap at least $\eta\Delta$ in every such cover, for some $\eta=\eta(b,\varepsilon)>0$ and all sufficiently large $\Delta$. Otherwise a sequence of covers with overlap $o(\Delta)$ would contradict~\eqref{eq:loadglobal}.

\section{Conflict-core bounds for forbidden induced stars}\label{sec:claw}
The load theorem requires a clique cover with controlled membership and overlap. For a general claw-free graph there need not be such a cover. The replacement is the decomposition of the neighbours of the endpoints of one edge into two exclusive sets and their common neighbourhood. Claw-freeness forces each exclusive set to be a clique. Counting these compulsory edges limits the number of conflicts.

\subsection{Claw-free graphs: all maximum degrees}
\begin{lemma}\label{lem:exactcount}
Let $uv$ be an edge of any graph $G$, let $X=\cgraph(G)$, and put $U=N_G[u]\cup N_G[v]$. Then
\begin{equation}\label{eq:exactcount}
 |N_X[uv]|=\sum_{w\in U}d_G(w)-e_G(U).
\end{equation}
\end{lemma}
\begin{proof}
An edge belongs to $N_X[uv]$ exactly when at least one of its endpoints lies in $U$. In the degree sum over $U$, edges with one endpoint in $U$ are counted once and edges with both endpoints in $U$ twice. Subtracting $e_G(U)$ counts every relevant edge exactly once, including $uv$.
\end{proof}

For a nonnegative integer $c$, define
\begin{equation}\label{eq:q}
 q(c)=\binom c2-\left\lfloor\frac{c^2}{4}\right\rfloor
      =\left\lceil\frac{c(c-2)}4\right\rceil.
\end{equation}
If a graph on $c$ vertices has independence number at most two, it has at least $q(c)$ edges. Indeed, its complement is triangle-free, and Mantel's inequality bounds the number of complement edges by $\lfloor c^2/4\rfloor$. 

\begin{lemma}\label{lem:clawcount}
Let $G$ be claw-free with maximum degree $\Delta\ge1$. For an edge $uv$, set $c=|N_G(u)\cap N_G(v)|$. Then
\begin{equation}\label{eq:Fbound}
 |N_{\cgraph(G)}[uv]|\le F_\Delta(c),
 \qquad
 F_\Delta(c)=\Delta^2+\Delta-1+(\Delta-3)c-c^2-q(c),
\end{equation}
where $0\le c\le\Delta-1$. In particular,
\begin{equation}\label{eq:completed}
 |N_{\cgraph(G)}[uv]|
 \le\frac65\Delta^2+\frac14
       -\frac54\left(c-\frac{2\Delta-5}{5}\right)^2
 \le\frac65\Delta^2+\frac14.
\end{equation}
\end{lemma}
\begin{proof}
Let $X=\cgraph(G)$. Put
\[
 A=N_G(u)\setminus N_G[v],\quad
 B=N_G(v)\setminus N_G[u],\quad
 C=N_G(u)\cap N_G(v),
\]
and write $a=|A|$, $b=|B|$, $c=|C|$. The sets $A$ and $B$ are cliques: two nonadjacent vertices of $A$, together with $v$, would be the leaves of a claw centred at $u$, and the argument for $B$ is symmetric. Also $G[C]$ has no independent triple, since all its vertices are adjacent to $u$. Thus
\begin{equation}\label{eq:compulsory}
 e_G(U)\ge 1+a+b+2c+\binom a2+\binom b2+q(c).
\end{equation}
Here $U=\{u,v\}\cup A\cup B\cup C$. Edges between different sets among $A,B,C$ have simply been omitted from this lower bound.

Using Lemma~\ref{lem:exactcount} and $d_G(w)\le\Delta$ gives
\begin{equation}\label{eq:abc}
 |N_X[uv]|\le (a+b+c+2)\Delta-1-a-b-2c-\binom a2-\binom b2-q(c).
\end{equation}
The degree restrictions give $a,b\le\Delta-1-c$. Increasing $a$ by one changes the right side by $\Delta-1-a$, which is positive whenever the increase is allowed. The same applies to $b$. We may therefore replace both by $\Delta-1-c$. Simplification gives~\eqref{eq:Fbound}. Finally, $q(c)\ge(c^2-2c)/4$ gives
\[
 F_\Delta(c)\le\Delta^2+\Delta-1+
  (\Delta-\tfrac52)c-\tfrac54c^2,
\]
and completing the square yields~\eqref{eq:completed}.
\end{proof}

\begin{corollary}\label{cor:finite}
For a claw-free graph with at least one edge,
\begin{equation}\label{eq:integerbound}
 \chis(G)\le \max_{0\le c\le\Delta-1}F_\Delta(c)
 \le\left\lfloor\frac65\Delta^2+\frac14\right\rfloor.
\end{equation}
\end{corollary}
\begin{proof}
A graph can be greedily coloured with at most its maximum degree plus one colours. Apply this to $X=\cgraph(G)$, whose maximum closed-neighbourhood size is bounded in Lemma~\ref{lem:clawcount}.
\end{proof}

\paragraph{The exceptional degrees.}
The real-valued bound already proves~\eqref{eq:EN} for even $\Delta\ge4$, since
\[
 \frac54\Delta^2-\left(\frac65\Delta^2+\frac14\right)
 =\frac{\Delta^2-5}{20}>0.
\]
For odd $\Delta\ge11$, the corresponding difference is $\Delta(\Delta-10)/20>0$. At $\Delta=1,2,9$, taking the floor gives $1,5,97$, respectively, exactly $M_1,M_2,M_9$. Thus only $\Delta=3,5,7$ remain. Their integer values are displayed in Table~\ref{tab:exception}.

\begin{table}[ht]
\centering
\caption{Exact values of $F_\Delta(c)$ needed in the small-degree proof. A dash means $c>\Delta-1$.}\label{tab:exception}
\begin{tabular}{c*{7}{r}r}
\toprule
$\Delta\backslash c$&0&1&2&3&4&5&6&$M_\Delta$\\\midrule
3&11&10&7&--&--&--&--&10\\
5&29&30&29&25&19&--&--&29\\
7&55&58&59&57&53&46&37&58\\\bottomrule
\end{tabular}
\end{table}

\begin{proof}[Proof of Theorem~\ref{thm:overview}]
Put $X=\cgraph(G)$. The case $\Delta=0$ is immediate, and Corollary~\ref{cor:finite} proves~\eqref{eq:coarseoverview}. The preceding comparison deals with all degrees other than $3,5,7$.

Suppose first that $\Delta=7$. If an edge $uv$ had $|N_X[uv]|=59$, Table~\ref{tab:exception} would force $c=2$. Every inequality in the proof of Lemma~\ref{lem:clawcount} would be an equality. The strict increase in~\eqref{eq:abc} forces $a=b=4$. Equality in~\eqref{eq:compulsory}, together with $q(2)=0$, says that the two vertices $z_1,z_2$ of $C$ are nonadjacent and that there are no edges from $A$ to $C$. For any $x\in A$, the three vertices $x,z_1,z_2$ are independent neighbours of $u$, a claw. This is impossible. Hence every closed neighbourhood has size at most $58$, and greedy colouring proves $\chis(G)\le58=M_7$.

Now let $\Delta=3$. Table~\ref{tab:exception} gives $\Delta(X)\le10$. By Brooks' theorem~\cite{Brooks1941}, every component of $X$ is 10-colourable unless it is $K_{11}$; odd cycles are already 3-colourable. Suppose that such a complete component exists and choose its vertex $uv$. Its closed neighbourhood has size eleven, so $c=0$ and equality forces $a=b=2$. Let $x,y$ be the two vertices of $A$. They are adjacent, and $xy$ has the common neighbour $u$. Therefore Table~\ref{tab:exception}, applied to $xy$, gives $|N_X[xy]|\le10$. But $xy$ conflicts with $uv$ through $ux$, so it belongs to the same complete component, where its closed neighbourhood would have size eleven. This contradiction proves $\chis(G)\le10=M_3$.

Finally let $\Delta=5$. Here $\Delta(X)\le29$, so Brooks' theorem reduces the proof to excluding a component $K_{30}$. For an edge $uv$ in such a component, its closed neighbourhood has size thirty, so Table~\ref{tab:exception} forces $c=1$ and equality forces $a=b=3$. Choose distinct $x,y\in A$, and let $z$ be the third vertex of $A$. The edge $xy$ has at least the two common neighbours $u,z$. Its closed neighbourhood therefore has size at most twenty-nine, again by the table. As $xy$ conflicts with $uv$, it lies in the same complete component, a contradiction. This proves $\chis(G)\le29=M_5$ and completes the proof.
\end{proof}

The equality arguments concern closed neighbourhoods in the entire conflict graph. They do not delete edges of $G$ or assume that an arbitrary subgraph of $\cgraph(G)$ has another line-square representation. This distinction is essential when applying Brooks' theorem.

\subsection{A common budget for larger forbidden stars}\label{subsec:budget}
For fixed $N\ge4$, put $k=N-2$. We work in $X[S]$, where $X=\cgraph(G)$ and $\varnothing\ne S\subseteq E(G)$; in particular, edges of $G$ outside $S$ still determine conflicts. Choose $uv\in S$ with the largest common-neighbour count $c$ among edges of $S$, and use the sets $A,B,C$ from Lemma~\ref{lem:clawcount}. The independence numbers of $G[A],G[B],G[C]$ are at most $k,k,k+1$, respectively. Moreover, $\alpha(G[A\cup C]),\alpha(G[B\cup C])\le k+1$.

We use normalized limits to avoid inessential rounding terms. For fixed $N$, take an arbitrary sequence of pairs $(G,S)$ with $\Delta\to\infty$. All the normalized quantities below are bounded independently of $|V(G)|$: the sets $A,B,C$ have size at most $\Delta$, and the closed conflict neighbourhood has size at most $2\Delta^2$. Pass to a subsequence on which these quantities converge. Write $x,y,s$ for the limits of $|A|/\Delta,|B|/\Delta,c/\Delta$, and put $r=1-s$. Then $0\le x,y\le r$. Set
\[
 f_k(z)=z-\frac{z^2}{2k},\qquad \ell_A=f_k(r)-f_k(x),\qquad
 \ell_B=f_k(r)-f_k(y).
\]
Write $t_A,t_B,t_C$ for the limits of the edge counts in $A,B,C$, divided by $\Delta^2$, minus $x^2/(2k)$, $y^2/(2k)$, and $s^2/(2(k+1))$, respectively. These quantities are nonnegative by Tur\'an's theorem. Write $m_A,m_B$ for the limits of $|E(G[A])\setminus S|/\Delta^2$ and $|E(G[B])\setminus S|/\Delta^2$. Let $u_A,u_B$ be the limits of $e_G(A,C)/\Delta^2$ and $e_G(B,C)/\Delta^2$. All are nonnegative. Let
\[
 \delta=2-\frac1k-\lim\frac{|N_{X[S]}[uv]|}{\Delta^2}.
\]
\begin{lemma}[Core budget]\label{lem:budget}
With the notation above,
\begin{align}
 \delta\ge {}&\left(1-\frac2k\right)s+\left(\frac1k+\frac1{2(k+1)}\right)s^2\notag\\
 &+\ell_A+\ell_B+t_A+t_B+t_C+u_A+u_B+m_A+m_B.\label{eq:budget}
\end{align}
\end{lemma}
\begin{proof}
The edges counted in $m_A,m_B$ belong to $N_X[uv]$ but not to $S$. Apply Lemma~\ref{lem:exactcount}, subtract their counts, and bound the degree sum by $\Delta|N_G[u]\cup N_G[v]|$. Keeping the edges in $A,B,C$ and between $A,C$ or $B,C$ in the subtraction yields, after normalization,
\[
 \lim\frac{|N_{X[S]}[uv]|}{\Delta^2}
 \le f_k(x)+f_k(y)+s-\frac{s^2}{2(k+1)}
 -t_A-t_B-t_C-u_A-u_B-m_A-m_B.
\]
Expanding $2f_k(1-s)+s-s^2/(2(k+1))$ gives~\eqref{eq:budget}.
\end{proof}

\paragraph{Endpoint replacement.}
We will repeatedly use the following elementary observation. If $H(z,s)$ is continuous and piecewise differentiable in $z\in[0,r]$, and $\partial H/\partial z\le1-1/k$, then
\begin{equation}\label{eq:replacement}
 \ell_A+H(x,s)\ge H(r,s),
\end{equation}
because $f_k'(z)=1-z/k\ge1-1/k$ and integration from $x$ to $r$ gives the inequality. The same holds on a restricted interval containing $x,r$, and for minima or maxima of finitely many such functions. This observation will justify the substitutions $x,y\mapsto r$ below.

\subsection{Four-leaf stars: a sharp degeneracy estimate}\label{subsec:four}
\begin{theorem}\label{thm:four}
Every $K_{1,4}$-free graph satisfies
\[
 \chi'_s(G)\le\chi'_{s,\ell}(G)\le(25/18+o(1))\Delta^2.
\]
Moreover, $25/18$ is the best possible asymptotic coefficient for an upper bound on the degeneracy of $L(G)^2$ over this class.
\end{theorem}
\begin{proof}[Proof of the upper bound]
Use Lemma~\ref{lem:budget} with $k=2$. The following argument applies to either exclusive neighbourhood, so we discuss $A$. Let $F_A=\overline{G[A]}$, which is triangle-free, and pass to a further subsequence with $q=\lim\Delta(F_A)/\Delta$. Set $t=t_A$ and $m=m_A$. The average degree of $F_A$ gives
\begin{equation}\label{eq:qbound}
 t\ge x^2/4-xq/2.
\end{equation}
If $q>s$, the neighbourhood of a maximum-degree vertex of $F_A$ is a clique in $G[A]$ of size $(q+o(1))\Delta$. All its edges have more than $c$ common neighbours in $G$ for large $\Delta$ and hence lie outside $S$. Thus $m\ge q^2/2$ and~\eqref{eq:qbound} yields
\begin{equation}\label{eq:bigq}
 t+m\ge x^2/4-xq/2+q^2/2\ge x^2/8.
\end{equation}

If $q\le s$, set $T=\max\{0,x^2/4-xs/2\}$. We have $t\ge T$. For $s>0$, count pairs of nonedges, one in $G[A]$ and one in $G[C]$. At least one of the four cross adjacencies must be present: otherwise their four endpoints would form an independent set in $G[A\cup C]$. A given cross edge is counted at most $\Delta(F_A)|C|$ times. Since the limits of the two nonedge counts divided by $\Delta^2$ are $x^2/4-t$ and $s^2/3-t_C$, we obtain
\[
 (x^2/4-t)(s^2/3-t_C)\le s^2 u_A.
\]
Consequently, minimizing the affine expression in $t_C\in[0,s^2/3]$,
\begin{align*}
 t+u_A+t_C/2&\ge t+\min\{(x^2/4-t)/3,\ s^2/6\}\\
 &\ge\min\{x^2/12+2T/3,\ T+s^2/6\}.
\end{align*}
For $s=0$ the last inequality also holds: $q=0$ forces $t\ge x^2/4$. Combining with~\eqref{eq:bigq}, and using $m,u_A,t_C\ge0$, gives
\begin{equation}\label{eq:phi}
 t_A+m_A+u_A+t_C/2\ge
 \min\{x^2/12+2T/3,\ T+s^2/6,\ x^2/8\}.
\end{equation}
The corresponding inequality for $B$ uses the other half of $t_C$; thus the common-neighbour surplus is charged only once in~\eqref{eq:budget}.

Each function on the right of~\eqref{eq:phi} has derivative at most $1/2$ on $[0,r]$ (with the same bound for the one-sided derivatives at the break in $T$), whereas $f_2'(z)=1-z/2\ge1/2$. Therefore, adding $\ell_A$ and its analogue for $B$ permits us to replace $x,y$ by $r=1-s$ in~\eqref{eq:phi}. Put $T_r=\max\{0,r^2/4-rs/2\}$. The resulting estimate is
\[
 \delta\ge\tfrac23s^2+2\min\{r^2/12+2T_r/3,\ T_r+s^2/6,\ r^2/8\}.
\]
For $0\le s\le1/3$, the three expressions after adding $2s^2/3$ and multiplying the terms inside the minimum by two are
\[
 \tfrac12-\tfrac53s+\tfrac{11}6s^2,\qquad
 \tfrac12-2s+\tfrac52s^2,\qquad
 \tfrac23s^2+\tfrac14(1-s)^2.
\]
The first two are decreasing on this interval, with endpoint values $4/27$ and $1/9$; the third has global minimum $2/11$. For $s\ge1/3$, the three expressions become $2s^2/3+r^2/6$, $s^2$, and $2s^2/3+r^2/4$, each at least $1/9$. Hence $\delta\ge1/9$ in every case. It follows that
\[
 \lim\frac{|N_{X[S]}[uv]|}{\Delta^2}\le\frac32-\frac19=\frac{25}{18}.
\]
This estimate is uniform: if it failed by any fixed $\varepsilon>0$ for infinitely many degrees, choosing a violating pair $(G,S)$ at each such degree and passing to the indicated subsequence would contradict the limit inequality. Thus every nonempty induced subgraph has a vertex whose closed neighbourhood has size at most $(25/18+o(1))\Delta^2$. Deleting such vertices successively and list-colouring in reverse order proves the asserted upper bound.
\end{proof}

\begin{proof}[Sharpness for degeneracy]
We give a construction for any fixed integer $j\ge3$. Choose a finite simple bipartite incidence graph of girth at least ten with left degrees $h\ge2$ and right degrees $j$. Such graphs exist: start with $K_{j,h}$ and use finite covers to remove successive shortest cycles. In a graph of girth $g$, label every edge by a distinct basis vector of a finite vector space over $\mathbb F_2$. The cover on pairs (vertex, vector) joins lifts by adding the edge label. Degrees and bipartiteness are preserved. A simple cycle in the cover projects to a cyclically non-backtracking closed walk (the covering map is locally bijective). Such a walk of length at most $g$ must itself be a cycle of length $g$, since any repeated vertex would give a shorter non-backtracking closed subwalk containing a cycle. Its label sum is nonzero, so it does not lift to a closed walk of that length. Repetition gives the required incidence graph.

Define $G_{j,h}$ on the right vertices, joining two if they have a common left neighbour. Each neighbourhood is the union of $j$ disjoint $(h-1)$-cliques, so $G_{j,h}$ is $K_{1,j+1}$-free and $\Delta=j(h-1)$. For an edge $uv$, its endpoint neighbourhood union consists of $2j-1$ cliques of size $h$, overlapping only at $u$ or $v$, with no additional edges. Indeed, the central block, the two endpoints, their remaining incident blocks, and the right neighbours of these blocks form a tree-shaped incidence configuration: an unintended identification gives a cycle of length at most six. An extra adjacency of two right vertices would give a second path of length two between them, besides the tree path of length at most six, yielding a cycle of length at most eight. The same argument excludes extra adjacencies within a single neighbourhood. The union has $(2j-1)h-2(j-1)$ vertices and $(2j-1)\binom h2$ edges. Lemma~\ref{lem:exactcount} gives
\[
 |N_{\cgraph(G_{j,h})}[uv]|=(h-1)\left(\frac{(2j-1)^2h}{2}-2j(j-1)\right).
\]
Thus the conflict graph is regular and its degeneracy, divided by $\Delta^2$, tends to $(2j-1)^2/(2j^2)$. Taking $j=3$ gives $25/18$, as asserted. Taking $j=4$ gives the lower bound $49/32$ for the five-leaf class, used below. For any sufficiently large integer degree $D$, take $h=\lfloor D/j\rfloor+1$ and add a disjoint $K_{D+1}$ if needed; the same asymptotic lower bound holds.
\end{proof}

\begin{proposition}\label{prop:incidencecolour}
For every fixed $j\ge3$, the ordinary and list strong chromatic indices of $G_{j,h}$ are both asymptotic to $(2j-1)h(h-1)/2$ as $h\to\infty$. Their coefficient relative to $\Delta^2$ is $(2j-1)/(2j^2)$.
\end{proposition}
\begin{proof}
The left vertices define covering cliques of size $h$. Each vertex of $G_{j,h}$ lies in $j$ of them, and two cliques intersect in at most one vertex. Each covering clique has load
\[
 W=h\,j(h-1)-\binom h2=(2j-1)h(h-1)/2.
\]
Theorem~\ref{thm:load} therefore proves both assertions. In fact this colouring conclusion needs only a linear incidence structure with the stated degrees; the stronger girth hypothesis was used to attain the extremal degeneracy, not for the colouring formula.
\end{proof}
For $j=3,4$ this gives coefficients $5/18$ and $7/32$, respectively, illustrating why sharp degeneracy need not imply sharp colouring.

\subsection{A uniform improvement for larger stars}\label{subsec:general}
The preceding argument uses triangle-freeness of the complements of the exclusive neighbourhoods. For higher forbidden-star orders, the appropriate replacement is a coupled triangle-surplus and missing-edge estimate.
\begin{lemma}[Variance-coupled budget]\label{lem:trianglesurplus}
In the notation of Lemma~\ref{lem:budget}, suppose $x>0$ and put
\[
 p=s/x,\quad U=t_A/x^2,\quad J=m_A/x^2,\quad L=U+J,\quad
 \gamma_k=\frac{2k-1}{2(k-1)}.
\]
Then
\begin{equation}\label{eq:varbudget}
 \frac1{2k^2}-\frac p{2k}\le B J+A U+2UJ-4\gamma_k U^2,
 \quad A=1-2/k+p,\quad B=1/k+1/(8\gamma_k)-p.
\end{equation}
The same inequality holds for the other exclusive neighbourhood with $y,t_B,m_B$ in place of $x,t_A,m_A$.
\end{lemma}
\begin{proof}
Write $H=G[A]$, $a=|A|$, $F=\overline H$, and let $T(J')$ count triangles of a graph $J'$. Inclusion--exclusion gives
\[
 T(H)=\binom a3-(a-2)e(F)+\sum_{z\in V(F)}\binom{d_F(z)}2-T(F).
\]
The complement $F$ is $K_{k+1}$-free, so Tur\'an's theorem in its neighbourhoods gives $3T(F)\le(k-2)\sum_z d_F(z)^2/(2(k-1))$. Retain the variance $V=\lim\Delta^{-3}\sum_z(d_H(z)-\overline d_H)^2$ after passing to a further subsequence; this is also the normalized variance of degrees in $F$. Writing $t=t_A$, and using $e(F)/\Delta^2\to(k-1)x^2/(2k)-t$, the identity yields
\[
 \liminf\frac{3T(H)}{\Delta^3}\ge
 \frac{x^3}{2k^2}-(1-2/k)xt+\frac{4\gamma_k t^2}{x}+\gamma_k V.
\]
Each edge of $H$ in $S$ has at most $c$ common neighbours. Each missing edge $ab$ has at most $(d_H(a)+d_H(b))/2$ common neighbours in $H$. Let $d_0(z)$ count incident missing edges, and put $m_0=|E(H)\setminus S|$. The missing-edge triangle contribution is at most
\[
 \tfrac12\sum_z d_H(z)d_0(z)
 =\overline d_H m_0+\tfrac12\sum_z(d_H(z)-\overline d_H)d_0(z).
\]
Since $\sum_z d_0(z)=2m_0$ and $d_0(z)\le |A|$, we have $\sum_zd_0(z)^2\le2|A|m_0$. Cauchy's inequality, with $m=m_A$, gives
\[
 \limsup\frac{3T(H)}{\Delta^3}\le
 s(x^2/(2k)+t)+(x/k+2t/x-s)m+\sqrt{xmV/2}.
\]
The inequality $\gamma_k V-\sqrt{xmV/2}\ge-xm/(8\gamma_k)$ follows by completing a square. Combine the two bounds and divide by $x^3$ to obtain~\eqref{eq:varbudget}.
\end{proof}

\begin{theorem}\label{thm:general}
For every fixed integer $N\ge5$, every $K_{1,N}$-free graph satisfies
\[
 \chi'_s(G)\le\chi'_{s,\ell}(G)\le(C_N+o(1))\Delta^2,
 \qquad C_N=\begin{cases}
 49/32,&N=5,\\
 1059/640,&N=6,\\
 2-1/k-1/(k^2-2k+1/6),&k=N-2\ge5.
 \end{cases}
\]
For $N=5$, the coefficient is asymptotically sharp for conflict-graph degeneracy.
\end{theorem}
\begin{proof}
Let $k=N-2\ge3$.

\emph{Five leaves ($k=3$).} Write $L_A=t_A+m_A$ and $b(s)=s/3+11s^2/24$. We establish two complementary bounds for $L_A$ and a cross-neighbourhood estimate. All arguments apply equally to $B$.

First, for $x>0$ and $t=t_A$, if $t<x^2/12$, then $F=\overline{G[A]}$ has more than $|A|^2/4$ edges for large $\Delta$. Edwards' book theorem (see~\cite[Corollary 2]{BN2005}) gives an edge of $F$ with at least $2e(F)/|A|-|A|/3$ common neighbours. The common neighbourhood is independent in the $K_4$-free graph $F$, hence is a clique in $G[A]$ of normalized size at least $x/3-2t/x$. If this last quantity exceeds $s$, all its edges lie outside $S$ and
\[
 L_A\ge t+\tfrac12(x/3-2t/x)^2\ge x^2/18.
\]
The last expression is increasing in $t\ge0$. Otherwise $t\ge x^2/6-sx/2$. If $t\ge x^2/12$ the first bound is already automatic. Thus, including $x=0$,
\begin{equation}\label{eq:bookbudget}
 L_A\ge h_b(x,s):=\max\{0,\min(x^2/18,x^2/6-sx/2)\}.
\end{equation}

Second, specialize Lemma~\ref{lem:trianglesurplus} to $k=3$ and rearrange~\eqref{eq:varbudget}. With the same $p,U,J$,
\[
 (13/30+2U-p)J\ge 1/18-p/6-(1/3+p)U+5U^2.
\]
For $0\le p\le1/4$, suppose $U+J<L_0=1/8-3p/8$. Substituting $J<L_0-U$ (the multiplier is positive) gives
\[
 7U^2+(1/10-2p-2L_0)U+1/18-p/6-(13/30-p)L_0<0.
\]
Completing the square bounds the left side below by $(-43425p^2+10830p+59)/100800$, positive at both endpoints of $[0,1/4]$ and hence throughout by concavity. This is a contradiction. When $p>1/4$,~\eqref{eq:bookbudget} implies the same desired bound, since $1/18\ge 1/8-3p/8$ and $1/6-p/2\ge1/8-3p/8$ for $p\le1/3$; for larger $p$ nonnegativity suffices. Therefore
\begin{equation}\label{eq:variancebudget}
 L_A\ge h_1(x,s):=x^2/8-3sx/8.
\end{equation}

Third, consider a nonedge $zw$ of $G[C]$. The common non-neighbours of $z,w$ in $A$ have independence number at most two, since $\alpha(G[A\cup C])\le4$. By Mantel's theorem their size is at most $2\sqrt{e(G[A])}+O(1)$. Summing over nonedges of $C$ and bounding the number of occurrences of any $A,C$ edge by $|C|$ gives
\[
 su_A\ge(3s^2/8-t_C)\bigl(x-2\sqrt{x^2/6+t_A}\bigr)_+.
\]
Here $(a)_+=\max(a,0)$. For $x>0$, $2\sqrt{x^2/6+t_A}\le9x/20+(x^2/6+t_A)/(9x/20)$, so the last positive part is at least $(97x/540-20L_A/(9x))_+$. Minimizing over $0\le t_C\le3s^2/8$ shows, for $s>0$,
\begin{equation}\label{eq:crossfive}
 L_A+u_A+t_C/2\ge L_A+\min\{(3s/8)(97x/540-20L_A/(9x))_+,3s^2/16\}.
\end{equation}
The right side is nondecreasing in $L_A$ when $s/x\le6/5$. We also have the joint Tur\'an bound $t_A+t_C+u_A\ge xs/4-x^2/24$, which implies $L_A+u_A+t_C/2\ge(xs/4-x^2/24)/2$.

We now show $\delta\ge13/96$. In each of the following replacements of $x,y$ by $r=1-s$, we use $f_3'(z)\ge2/3$ and the fact that the one-sided derivatives of the lower bounds in question are at most $2/3$.
\begin{itemize}
\item If $0\le s\le5/32$, use~\eqref{eq:variancebudget}, whose derivative is at most $1/4$. Then $\delta\ge b(s)+2h_1(r,s)=1/4-11s/12+35s^2/24$. It decreases on the interval and has minimum $3499/24576>13/96$.
\item If $5/32\le s\le2/11$, use~\eqref{eq:bookbudget}, with derivative at most $1/3$. Since $h_b(r,s)=r^2/18$, we obtain $\delta\ge b(s)+r^2/9$, increasing on this interval, with the same minimum.
\item If $2/11\le s\le1/4$, a value $x\le r/2$ or $y\le r/2$ already gives $\delta\ge r/3>13/96$ by the corresponding $\ell$ term. Otherwise $s/x,s/y\le2/3$. For $r/2\le z\le r$ set $h(z)=(z^2/6-sz/2)_+=h_b(z,s)$; the equality follows from $r\le9s/2$. By~\eqref{eq:crossfive} we may lower bound each side by the minimum of
\[
 h(z)+(3s/8)(97z/540-20h(z)/(9z)),\qquad h(z)+3s^2/16.
\]
On this interval $s/z\le2/3$, so the monotonicity in $L_A$ justifies this substitution. Dropping the positive-part sign only weakens the first lower bound. On either side of $z=3s$ these functions have derivatives at most $1/3$ (the first has derivative $97s/1440$ below $3s$ and $z/3-s/2-103s/1440$ above it). Substitution of $r$ gives
\[
 \delta\ge\min\{1/3-1063s/720+1993s^2/720,\ 1/3-4s/3+13s^2/6\}.
\]
Both quadratics decrease on the interval, with values $527/3840$ and $13/96$ at $s=1/4$.
\item If $s\ge1/4$, the joint Tur\'an bound, whose half has derivative at most $1/8$, gives $\delta\ge b(s)+rs/4-r^2/24=s^2/6+2s/3-1/24\ge13/96$.
\end{itemize}
In all cases the two half-charges of $t_C$ sum to exactly $t_C$ in Lemma~\ref{lem:budget}. We conclude $5/3-\delta\le49/32$. The construction $G_{4,h}$ gives matching asymptotic degeneracy, proving sharpness for $N=5$ as well.

\emph{The uniform estimate ($k\ge4$).} When $k\ge4$ and $x>0$, we have $B\le A$ in~\eqref{eq:varbudget}. Substituting $J=L-U$ and maximizing the remaining quadratic gives the useful bounds
\begin{align}
 \frac1{2k^2}-\frac p{2k}
 &\le B L+(A-B+2L)U-(2+4\gamma_k)U^2 \notag\\
 &\le B L+\frac{(A-B+2L)^2}{4(2+4\gamma_k)},\label{eq:varquad}\\
 \frac1{2k^2}-\frac p{2k}&\le A L+\frac{L^2}{2+4\gamma_k}.\label{eq:varlinear}
\end{align}
The second estimate uses $U,J\ge0$ and $B\le A$ before maximizing $2LU-(2+4\gamma_k)U^2$.

\emph{Six leaves ($k=4$).} Here $\gamma_k=7/6$, $A=1/2+p$, and $B=5/14-p$. For $0\le p<1/4$, suppose $L<L_0=1/24-p/6$. Since $A+L_0/(2+4\gamma_k)\le3/4$, inequality~\eqref{eq:varlinear} contradicts $(3/4)L_0=1/32-p/8$. Hence $L\ge L_0$ (also true for $p\ge1/4$ by nonnegativity). For $0\le p\le1/7$, let $L_1=3/40-2p/5$. The right side of~\eqref{eq:varquad} is strictly increasing in $L\ge0$, and its value at $L=L_1$ is strictly below $1/32-p/8$: the difference is
\[
 \frac{-711872p^2+104272p+1957}{1568000}.
\]
This concave polynomial is positive at both endpoints of $[0,1/7]$, with respective values $1957/1568000$ and $93/62720$. Thus $L\ge L_1$ on that interval. For $p\ge1/7$, $L_1\le L_0$. Multiplying back by $x^2$, including $x=0$, gives
\[
 t_A+m_A\ge h(x,s):=\max\{3x^2/40-2sx/5,\ x^2/24-sx/6,\ 0\}.
\]
Each term has derivative in $x$ at most $3/20$, whereas $f_4'(x)\ge3/4$. Substitution of $x=y=r$ in the core budget therefore gives $\delta\ge s/2+7s^2/20+2h(r,s)$. On $[0,1/8]$ the first term in the maximum gives $3/20-3s/5+13s^2/10$, decreasing to $61/640$. On $[1/8,1/5]$ the second gives $1/12+23s^2/30$, increasing from $61/640$. On $[1/5,1]$ the base term is at least $57/500$. Thus $\delta\ge61/640$ and the coefficient is $7/4-61/640=1059/640$.

\emph{Seven or more leaves ($k\ge5$).} Put
\[
 a_k=1-2/k+1/(6k^2),\quad
 \alpha_k=1/(2k^2a_k),\quad
 \beta_k=1/(2ka_k)+1/(2k^2a_k^2).
\]
For $0\le p\le1/k$, if $L<1/k^2$, then~\eqref{eq:varlinear} and $2+4\gamma_k>6$ give
\[
 L\ge \frac{1/(2k^2)-p/(2k)}{a_k+p}.
\]
The same bound holds if $L\ge1/k^2$, since the right side is at most $\alpha_k<1/k^2$. This convex rational function lies above its tangent at $p=0$, namely $\alpha_k-\beta_k p$. For $p\ge1/k$ the tangent is negative. Hence in all cases, also for $x=0$,
\[
 t_A+m_A\ge \alpha_k x^2-\beta_k sx.
\]
Its derivative in $x$ is at most $2\alpha_k\le1-1/k$. Replace $x,y$ by $r$ as before in Lemma~\ref{lem:budget} to obtain
\begin{align*}
 \delta\ge{}&2\alpha_k+(1-2/k-4\alpha_k-2\beta_k)s\\
 &+\left(1/k+1/(2(k+1))+2\alpha_k+2\beta_k\right)s^2.
\end{align*}
Here $a_k$ increases and $\alpha_k,\beta_k$ decrease for $k\ge5$, and the linear coefficient at $k=5$ is $1233/41405>0$. Thus $\delta\ge2\alpha_k=1/(k^2-2k+1/6)$, proving the asserted coefficient. These arguments are uniform by the subsequence reasoning in Theorem~\ref{thm:four}; list colouring follows by deletion and reverse greedy colouring.
\end{proof}

\begin{table}[ht]
\centering
\caption{Leading coefficients for larger forbidden stars. The first column of bounds is the star-specific estimate of~\cite{DJS2020}; the second is the bound obtained here for lists.}\label{tab:star}
\begin{tabular}{ccc}\toprule
$N$ & Previous star-specific coefficient & Core coefficient\\\midrule
4 & $3/2$ & $25/18\;(1.388889)$\\
5 & $5/3$ & $49/32\;(1.531250)$\\
6 & $7/4$ & $1059/640\;(1.654688)$\\
7 & $9/5$ & $789/455\;(1.734066)$\\
$N\ge7$ & $2-1/k$ & $2-1/k-1/(k^2-2k+1/6)$, $k=N-2$\\\bottomrule
\end{tabular}
\end{table}
These are improvements over the star-specific bounds of~\cite{DJS2020}. For $N\ge6$ we make no claim of a record numerical colouring bound: recent general-graph preprints report smaller ordinary coefficients~\cite{Wang2026,Kang2026}, and~\cite{Kang2026} also reports a list coefficient $1.5924$. These preprints are not used in our proofs. For $N=4,5$, sharpness concerns degeneracy; Proposition~\ref{prop:incidencecolour} quantifies the different colouring behaviour of the extremal construction.

\section{Exact colourings and the scope of the method}\label{sec:perfect}
The core budget controls degeneracy. An exact colouring instead requires a mechanism for reusing colours. We record two such mechanisms in claw-free/perfect intersections and explain why perfectness of $G$ alone is insufficient.

\begin{theorem}\label{thm:cobipartite}
Let $G$ be cobipartite, with vertex partition into cliques $A,B$ (either may be empty). Define a bipartite graph $H$ on $E(G[A])$ and $E(G[B])$, joining $xy$ to $zw$ if $xz,xw,yz,yw\notin E(G)$. Then
\begin{equation}\label{eq:cobipartite}
 \chis(G)=|E(G)|-\nu(H)\le\Delta(G)^2,
\end{equation}
where $\nu(H)$ is the maximum matching size. Moreover, $\cgraph(G)$ is cobipartite and perfect.
\end{theorem}
\begin{proof}
Every cross edge between $A$ and $B$ conflicts with every edge of $G$ and needs a private colour. Edges inside the same part pairwise conflict. Thus every remaining colour class consists of a single edge or a compatible pair represented by an edge of $H$. The two-edge classes form a matching, and a maximum matching saves exactly $\nu(H)$ colours.

The sets $E(G[A])\cup E_G(A,B)$ and $E(G[B])$ are cliques in $\cgraph(G)$, so it is cobipartite. To see perfectness directly, if $Y$ is cobipartite with bipartite complement $F$, then $\chi(Y)=|V(Y)|-\nu(F)$ and $\omega(Y)=|V(Y)|-\tau(F)$. K\H{o}nig's theorem equates matching and vertex-cover sizes, and the argument applies to every induced subgraph.

For the numerical bound, a disconnected cobipartite graph has clique components, on which colours can be reused. A complete graph satisfies $\binom{\Delta+1}{2}\le\Delta^2$ when $\Delta\ge1$. In the remaining connected case both parts are nonempty and have a cross edge. Neither part can have size $\Delta+1$, since such a clique has no degree available for a cross edge. Hence $|V(G)|\le2\Delta$, and $\chis(G)\le|E(G)|\le\Delta^2$. The edgeless case is immediate.
\end{proof}

\begin{proposition}[Classical chordal formula]\label{prop:chordal}
For a nonempty chordal graph $G$,
\begin{equation}\label{eq:chordal}
 \chis(G)=\max_{K\text{ a clique in }G}
 \left(\sum_{v\in K}d_G(v)-\binom{|K|}{2}\right)
 \le\binom{\Delta(G)+1}{2}.
\end{equation}
The maximum may be restricted to maximal cliques.
\end{proposition}
\begin{proof}
Represent $G$ as the intersection graph of subtrees $T_v$ of a tree~\cite{Gavril1974}. For $uv\in E(G)$, the union $S_{uv}=T_u\cup T_v$ is a subtree, and two edges conflict exactly when their unions intersect. Thus $\cgraph(G)$ is chordal~\cite{Cameron1989}. Subtree intersection graphs are perfect, and subtrees of a tree have the Helly property.

At a host-tree node $t$, put $K_t=\{v:t\in T_v\}$. The subtrees $S_e$ through $t$ correspond exactly to edges incident with the clique $K_t$. Conversely, all edges incident with a clique conflict. Their number is $\sum_{v\in K}d_G(v)-\binom{|K|}{2}$, proving the equality. Enlarging $K$ cannot decrease its incident edge set. Finally, for $k=|K|\le\Delta+1$, $k\Delta-\binom k2\le\binom{\Delta+1}{2}$, because the difference is $(\Delta-k)(\Delta-k+1)/2\ge0$.
\end{proof}

Perfectness of $G$ alone does not imply perfectness of $\cgraph(G)$: $C_{10}$ is perfect, but alternate vertices of $\cgraph(C_{10})=C_{10}^2$ induce $C_5$.

The load theorem separates colour reuse from sharp degeneracy. For fixed covering multiplicity, exceeding the $1/2$ coefficient requires linear-sized clique overlap. Extending colour reuse to arbitrary forbidden-star graphs remains open here, including the Erd\H{o}s--Ne\v{s}et\v{r}il bound for all $K_{1,4}$-free graphs.

\paragraph{Funding.}
This work was supported by the Natural Science Foundation of Xinjiang Uygur Autonomous Region (Grant No. 2025D01C38) and the National Natural Science Foundation of China (Grant No. 12461066).


\begin{thebibliography}{99}
\small\raggedright
\setlength{\itemsep}{1pt}
\bibitem{BN2005} B. Bollob\'as and V. Nikiforov, Books in graphs, \emph{European J. Combin.} \textbf{26} (2005), 259--270. \href{https://doi.org/10.1016/j.ejc.2004.01.007}{DOI}.
\bibitem{BPP2022} M. Bonamy, T. Perrett and L. Postle, Colouring graphs with sparse neighbourhoods: Bounds and applications, \emph{J. Combin. Theory Ser. B} \textbf{155} (2022), 278--317. \href{https://doi.org/10.1016/j.jctb.2022.01.009}{DOI}.
\bibitem{Brooks1941} R.~L. Brooks, On colouring the nodes of a network, \emph{Proc. Cambridge Philos. Soc.} \textbf{37} (1941), 194--197.
\bibitem{BJ2018} H. Bruhn and F. Joos, A stronger bound for the strong chromatic index, \emph{Combin. Probab. Comput.} \textbf{27} (2018), 21--43. \href{https://doi.org/10.1017/S0963548317000244}{DOI}.
\bibitem{Cameron1989} K. Cameron, Induced matchings, \emph{Discrete Appl. Math.} \textbf{24} (1989), 97--102. \href{https://doi.org/10.1016/0166-218X(92)90275-F}{DOI}.
\bibitem{DHKV2026} E. Davey, E. Hurley, R. de Joannis de Verclos, R.~J. Kang and J. Volec, Strong edge-colouring via local flag algebras, preprint (2026), \href{https://arxiv.org/abs/2607.17421}{arXiv:2607.17421}.
\bibitem{DJS2020} M. D\k{e}bski, K. Junosza-Szaniawski and M. \'Sleszy\'nska-Nowak, Strong chromatic index of $K_{1,t}$-free graphs, \emph{Discrete Appl. Math.} \textbf{284} (2020), 53--60. \href{https://doi.org/10.1016/j.dam.2020.03.024}{DOI}.
\bibitem{DS2021} M. D\k{e}bski and M. \'Sleszy\'nska-Nowak, Strong cliques in claw-free graphs, \emph{Graphs Combin.} \textbf{37} (2021), 2581--2593. \href{https://doi.org/10.1007/s00373-021-02379-6}{DOI}.
\bibitem{FSGT1990} R.~J. Faudree, R.~H. Schelp, A. Gy\'arf\'as and Zs. Tuza, The strong chromatic index of graphs, \emph{Ars Combin.} \textbf{29B} (1990), 205--211.
\bibitem{Gavril1974} F. Gavril, The intersection graphs of subtrees in trees are exactly the chordal graphs, \emph{J. Combin. Theory Ser. B} \textbf{16} (1974), 47--56. \href{https://doi.org/10.1016/0095-8956(74)90094-X}{DOI}.
\bibitem{GMS2013} O. Glebova, Y. Metelsky and P. Skums, Krausz dimension and its generalizations in special graph classes, \emph{Discrete Math. Theor. Comput. Sci.} \textbf{15}(1) (2013), 107--120. \href{https://doi.org/10.46298/dmtcs.623}{DOI}.
\bibitem{HJK2022} E. Hurley, R. de Joannis de Verclos and R.~J. Kang, An improved procedure for colouring graphs of bounded local density, \emph{Adv. Combin.} (2022), Paper No.~7, 33~pp. \href{https://doi.org/10.19086/aic.2022.7}{DOI}.
\bibitem{Kahn1996} J. Kahn, Asymptotically good list-colorings, \emph{J. Combin. Theory Ser. A} \textbf{73} (1996), 1--59. \href{https://doi.org/10.1006/jcta.1996.0001}{DOI}.
\bibitem{Kang2026} R.~J. Kang, Halfway to the Erd\H{o}s--Ne\v{s}et\v{r}il conjecture?, preprint record (26 November 2026), \href{https://aixiv.online/abs/2611.02965}{aiXiv:2611.02965}; Zenodo record 24545027.
\bibitem{LL2023} Y. Lin and W. Lin, The tight bound for the strong chromatic indices of claw-free subcubic graphs, \emph{Graphs Combin.} \textbf{39} (2023), article 58. Preprint: \href{https://arxiv.org/abs/2207.10264}{arXiv:2207.10264}.
\bibitem{MR1997} M. Molloy and B. Reed, A bound on the strong chromatic index of a graph, \emph{J. Combin. Theory Ser. B} \textbf{69} (1997), 103--109. \href{https://doi.org/10.1006/jctb.1997.1724}{DOI}.
\bibitem{PS1989} N. Pippenger and J. Spencer, Asymptotic behavior of the chromatic index for hypergraphs, \emph{J. Combin. Theory Ser. A} \textbf{51} (1989), 24--42. \href{https://doi.org/10.1016/0097-3165(89)90074-5}{DOI}.
\bibitem{Wang2026} R. Wang, An improved bound on the strong chromatic index via local flag algebras, preprint (2026), version 2. \href{https://arxiv.org/abs/2611.22031v2}{arXiv:2611.22031v2}.
\end{thebibliography}
\end{document}